\documentclass[a4paper,reqno, 12pt]{amsart}
\usepackage{amssymb, amsmath, amsthm, mathtools, hyperref, titlesec, amsaddr, xcolor}
\makeatletter
\@namedef{subjclassname@2020}{%
	\textup{2020} Mathematics Subject Classification}
\makeatother
\usepackage[misc,geometry]{ifsym}
\newtheorem{theorem}{Theorem}[section]

\newtheorem{lemma}[theorem]{Lemma}
\newtheorem{corollary}[theorem]{Corollary}

\theoremstyle{definition}

\newtheorem{example}[theorem]{Example}
\theoremstyle{remark}

\newtheorem{remark}[theorem]{Remark}
\DeclareMathOperator{\rad}{rad} 
 
\newcommand\norm[1]{\left\lVert#1\right\rVert}

\DeclareMathOperator{\tr}{Tr}
\DeclareMathOperator{\spann}{span}

\DeclarePairedDelimiter\abs{\lvert}{\rvert}
\newcommand{\field}{\mathbb{C}}
\titleformat{\section}{\normalfont\scshape}{\thesection}{1em}{}
\title[Spectra of Exponentials and Commutativity]{Spectra of Exponentials and Commutativity in Banach Algebras}

\author{Muhammad Hassen}
\address{University of Johannesburg, Johannesburg, South Africa}
\email{mhassen@uj.ac.za}


\begin{document}
	
	\begin{abstract}
		Let $A$ be a semisimple complex unital Banach algebra. We show that $A$ is commutative if and only if there exists $K\geq0$ such that $\rho\left(e^xe^y\right)\leq K\rho\left(e^{x+y}\right)$ for all $x,y\in A$. In particular, $A$ is commutative if and only if $\sigma\left(e^xe^y\right)=\sigma\left(e^{x+y}\right)$ for all $x,y\in A$. This settles a question left open by Brits, Schulz and Tour\'e, who showed that the above spectral-radius inequality forces every algebraic element of $A$ to be central, and hence obtained commutativity for $C^\star$-algebras. In fact, it suffices that $\sup_{t>0}\rho\left(e^{a+tb}e^{-tb}\right)<\infty$ for all $a,b\in A$. The proof uses continuous irreducible representations, Jacobson's Density Theorem and an explicit computation in $M_2(\field)$. Without semisimplicity, the conclusions hold modulo the radical.
	\end{abstract}
	\maketitle
	\section{Introduction}\label{intro}
	Throughout this paper, $(A,\norm{\cdot})$ denotes a complex unital Banach algebra with identity $\mathbf 1$, and $G(A)$ denotes its group of invertible elements. For $a\in A$, its spectrum and spectral radius are defined, respectively, by
	\[
	\sigma_A(a)=\{\lambda\in\mathbb C:\lambda\mathbf 1-a\notin G(A)\}, \qquad\rho_A(a)=\sup\{|\lambda|:\lambda\in\sigma(a)\},
	\]
	with the subscripts omitted whenever the context is clear as to which algebra is concerned in discussion. The commutator of $x,y\in A$ is $[x,y]=xy-yx$ and by the centre of $A$ we mean
	\[
	Z(A)=\{a\in A:[a,x]=0\text{ for all }x\in A\}.
	\]
	The Jacobson radical of $A$ is denoted by $\operatorname{rad}(A)$, and $A$ is called \emph{semisimple} if $\operatorname{rad}(A)=\{0\}$. For $x\in A$ the exponential of $x$ is given by the norm-convergent series
	\[
	e^x=\sum_{n=0}^\infty\frac{x^n}{n!}.
	\]
	If $x$ and $y$ commute then $e^xe^y=e^{x+y}$, and it is well known that, conversely, the exponential identity $e^xe^y=e^{x+y}$ holding for all $x,y\in A$ forces $A$ to be commutative \cite{exp}. The question we address is to what extent this identity can be replaced by a spectral one.\\
	Spectral characterizations of commutativity have a long history. Aupetit \cite{aupetitpaper}, as well as Zem{\'{a}}nek \cite{Zemanek} and Pt\'ak and Zem{\'{a}}nek \cite{ptak1977uniform}, showed that a semisimple Banach algebra $A$ is commutative if and only if the spectral radius is uniformly continuous on $A$, if and only if it is Lipschitz continuous, subadditive, or submultiplicative on $A$. Aupetit's methods rely on subharmonicity of the spectral radius, whereas those of Zem{\'{a}}nek and Pt\'ak are closer to classical complex analysis and representation theory; Pt\'ak \cite{ptak1978derivations} also used algebraically irreducible representations together with Jacobson transitivity to pass from spectral-radius conditions to commutativity modulo the radical.\\
	Brits, Schulz and Tour\'e \cite{exp} compared $e^xe^y$ and $e^{x+y}$ with respect to the spectral radius and the number of elements in the spectrum. They proved that if $A$ is semisimple and there exists $K>0$ such that
	\begin{equation}\label{BSTcond}
		\rho\left(e^xe^y\right)\leq K\rho\left(e^{x+y}\right)\qquad\text{for all }x,y\in A,
	\end{equation}
	then every algebraic element of $A$ is central \cite[Theorem~2.1]{exp}. Since every non-commutative $C^\star$-algebra contains non-zero nilpotent elements, it follows that a $C^\star$-algebra satisfying (\ref{BSTcond}) is commutative \cite[Corollary~2.2]{exp}. For a general semisimple Banach algebra, however, the conclusion of \cite[Theorem~2.1]{exp} says nothing about commutativity when $A$ has few algebraic elements, and the authors expressed the belief that (\ref{BSTcond}) implies commutativity of $A$, while noting that this might be hard to prove \cite[Section~2]{exp}. They also showed, by means of a Banach algebra of Duncan and Tullo \cite{duncan1974} which has no non-zero quasinilpotent elements, that the cardinality condition $\#\sigma\left(e^xe^y\right)\leq\#\sigma\left(e^{x+y}\right)$ for all $x,y\in A$ does not imply commutativity \cite[Example~2.3]{exp}, and that (\ref{BSTcond}) cannot be localized to a ball in $A$ \cite[Remark~2.4]{exp}. Finally, commutativity of $A$ was characterized in \cite[Theorem~3.2]{exp} by the conditions $\#\sigma\left(e^{x+y}-e^xe^y\right)=1$, and $\#\sigma\left(e^{x+y}e^{-x}e^{-y}\right)=1$, on an open subset of $A$.\\
	In this paper we confirm that (\ref{BSTcond}) characterizes commutative semisimple Banach algebras (Theorem \ref{main}). Consequently,
	\[
	\sigma\left(e^xe^y\right)=\sigma\left(e^{x+y}\right)\qquad\text{for all }x,y\in A
	\]
	if and only if $A$ is commutative (Corollary \ref{mainspec}). The key observation is that, for fixed $a,b\in A$, the pairs $x=a+tb$ and $y=-tb$ satisfy $x+y=a$ for every $t$, so that (\ref{BSTcond}) gives the uniform bound
	\[
	\rho\left(e^{a+tb}e^{-tb}\right)\leq K\rho\left(e^a\right)\qquad(t>0).
	\]
	We show that in a non-commutative semisimple Banach algebra this bound fails for suitable $a,b\in A$ (Lemma \ref{unbounded}). As in \cite{ptak1978derivations,z79}, the approach is representation-theoretic: we pass to a continuous irreducible representation, use Jacobson's Density Theorem \cite[Theorem~4.2.5]{a91} to find a two-dimensional invariant subspace on which $a$ and $b$ act as the matrix units $E_{12}$ and $E_{21}$, and read off a spectral value that is too large. We also show that the Duncan--Tullo algebra of \cite[Example~2.3]{exp} violates (\ref{BSTcond}) already with $K=1$ at an explicit pair of elements (Example \ref{DTexample}).
	\section{Preliminaries}\label{prelim}
	We note here the standard representation-theoretic results that will be used. The first allows spectral information obtained in continuous irreducible representations to be transferred back to the algebra.
	\begin{theorem}[{\cite[Theorem~4.2.1]{a91}}]\label{4.2.1}
		Let $A$ be a Banach algebra. Then we have the following properties:
		\begin{enumerate}
			\item[\textnormal{(i)}] The radical of $A$ is the intersection of the kernels of all continuous irreducible representations of $A$.
			\item[\textnormal{(ii)}] For every $x\in A$ the spectrum of $x$ is the
			union of all the spectra of the $\pi(x)$ in the corresponding algebras $\pi(A)$ for all
			continuous irreducible representations of $A$.
		\end{enumerate}
	\end{theorem}
	\begin{theorem}[Jacobson's Density Theorem, {\cite[Theorem~4.2.5]{a91}}]\label{JDT}
		Let $\pi$ be a continuous irreducible representation of a Banach algebra $A$
		on a Banach space $X$. If
		$\{\xi_1,\ldots,\xi_n\}$ is a linearly independent subset of $X$ and
		$\{\eta_1,\ldots,\eta_n\}$
		is any subset of $X$, then there exists $x\in A$ such
		that $\pi(x)\xi_i=\eta_i$ for $i=1,\ldots,n$.
	\end{theorem}
	Throughout, $E_{ij}$ denotes the standard matrix unit in $M_2(\field)$, and $\tr$ denotes the trace of a matrix. The following computation in $M_2(\field)$ is the source of the unbounded spectral radii in Section \ref{sec2}.
	\begin{lemma}\label{matrix}
		For $s>0$ let
		\[
		M(s)=e^{E_{12}+s^2E_{21}}e^{-s^2E_{21}}\in M_2(\field).
		\]
		Then
		\[
		\tr M(s)=2\cosh s-s\sinh s=\left(1-\tfrac s2\right)e^{s}+\left(1+\tfrac s2\right)e^{-s}.
		\]
		Consequently, $M(s)$ has an eigenvalue $\mu(s)$ with $\abs{\mu(s)}\geq\frac12\abs{\tr M(s)}$, and $\abs{\mu(s)}\to\infty$ as $s\to\infty$.
	\end{lemma}
	\begin{proof}
		Put $N=E_{12}+s^2E_{21}$. Then $N^2=s^2I$, so that $N^{2k}=s^{2k}I$ and $N^{2k+1}=s^{2k}N$ for every $k\geq0$, whence
		\[
		e^{N}=\sum_{k=0}^\infty\frac{s^{2k}}{(2k)!}I+\sum_{k=0}^\infty\frac{s^{2k}}{(2k+1)!}N=\cosh(s)I+\frac{\sinh s}{s}N=\begin{bmatrix}\cosh s&\frac{\sinh s}{s}\\ s\sinh s&\cosh s\end{bmatrix}.
		\]
		Since $E_{21}^2=0$ we have $e^{-s^2E_{21}}=I-s^2E_{21}$, and therefore
		\[
		M(s)=\begin{bmatrix}\cosh s&\frac{\sinh s}{s}\\ s\sinh s&\cosh s\end{bmatrix}\begin{bmatrix}1&0\\ -s^2&1\end{bmatrix}=\begin{bmatrix}\cosh s-s\sinh s&\frac{\sinh s}{s}\\ s\sinh s-s^2\cosh s&\cosh s\end{bmatrix}.
		\]
		This gives the stated trace. If $\mu_1,\mu_2$ are the eigenvalues of $M(s)$, then $\abs{\tr M(s)}=\abs{\mu_1+\mu_2}\leq2\max\{\abs{\mu_1},\abs{\mu_2}\}$, which gives an eigenvalue $\mu(s)$ with $\abs{\mu(s)}\geq\frac12\abs{\tr M(s)}$. Finally, for $s>2$,
		\[
		\abs{\tr M(s)}\geq\left(\tfrac s2-1\right)e^{s}-\left(1+\tfrac s2\right)e^{-s}\longrightarrow\infty\qquad(s\to\infty).
		\]
	\end{proof}
	
	\section{Commutativity via Spectra of Exponentials}\label{sec2}
	The following lemma is the key result of the paper. It shows that in a non-commutative semisimple Banach algebra, the elements $e^xe^y$ with $x+y$ fixed can have arbitrarily large spectral radius.
	\begin{lemma}\label{unbounded}
		Let $A$ be a semisimple Banach algebra. Then $A$ is commutative if and only if
		\[
		\sup_{t>0}\rho\left(e^{a+tb}e^{-tb}\right)<\infty\qquad\text{for all }a,b\in A.
		\]
	\end{lemma}
	\begin{proof}
		If $A$ is commutative then $e^{a+tb}e^{-tb}=e^a$ for all $a,b\in A$ and $t>0$, so the supremum equals $\rho\left(e^a\right)<\infty$. For the reverse implication, suppose that $A$ is not commutative. We shall find $a,b\in A$ such that
		\begin{equation}\label{unb}
			\sup_{t>0}\rho\left(e^{a+tb}e^{-tb}\right)=\infty.
		\end{equation}
		Since $A$ is not commutative, there exist $x_0,y_0\in A$ such that $[x_0,y_0]\notin\{0\}=\rad(A)$. By Theorem \ref{4.2.1} (i) there exists a continuous irreducible representation $\pi$ of $A$ on a Banach space $X$ such that $\pi(x_0)\pi(y_0)\neq\pi(y_0)\pi(x_0)$. In particular, $\pi(A)$ is not commutative, and since any two linear operators on a one-dimensional space commute, $\dim X\geq2$. Choose a linearly independent set $\{\xi_1,\xi_2\}\subseteq X$. By Jacobson's Density Theorem there exist $a,b\in A$ such that
		\[
		\pi(a)\xi_1=0,\quad\pi(a)\xi_2=\xi_1\qquad\text{and}\qquad\pi(b)\xi_1=\xi_2,\quad\pi(b)\xi_2=0.
		\]
		Let $V=\spann\{\xi_1,\xi_2\}$. Then $V$ is invariant under $\pi(a)$ and $\pi(b)$, and with respect to the basis $\{\xi_1,\xi_2\}$ of $V$, the restrictions $\pi(a)|_V$ and $\pi(b)|_V$ have matrices $E_{12}$ and $E_{21}$, respectively.\\
		Now fix $s>0$, put $t=s^2$, and let $x=e^{a+tb}e^{-tb}$. Since $\pi$ is continuous and $\pi(\mathbf 1)=I$,
		\[
		\pi(x)=e^{\pi(a)+t\pi(b)}e^{-t\pi(b)}.
		\]
		Since $V$ is finite-dimensional, and hence closed, and is invariant under $T=\pi(a)+t\pi(b)$ and under $\pi(b)$, every partial sum of the exponential series of $T$ and of $-t\pi(b)$ maps $V$ into $V$; thus $V$ is invariant under $e^{T}$ and $e^{-t\pi(b)}$, and
		\[
		e^{T}\big|_V=e^{T|_V},\qquad e^{-t\pi(b)}\big|_V=e^{-t\pi(b)|_V}.
		\]
		Hence $V$ is invariant under $\pi(x)$, and the matrix of $\pi(x)|_V$ with respect to $\{\xi_1,\xi_2\}$ is
		\[
		e^{E_{12}+s^2E_{21}}e^{-s^2E_{21}}=M(s),
		\]
		where $M(s)$ is as in Lemma \ref{matrix}. Let $\mu(s)$ be the eigenvalue of $M(s)$ given by Lemma \ref{matrix}, and let $0\neq v\in V$ be a corresponding eigenvector. Then $\pi(x)v=\mu(s)v$, so that $\mu(s)I-\pi(x)$ is not injective and, consequently, not invertible in $\pi(A)$. Therefore $\mu(s)\in\sigma_{\pi(A)}\left(\pi(x)\right)$, and Theorem \ref{4.2.1} (ii) implies that $\mu(s)\in\sigma_A(x)$. As a result,
		\[
		\rho\left(e^{a+s^2b}e^{-s^2b}\right)\geq\abs{\mu(s)}\geq\tfrac12\abs{\tr M(s)}\qquad\text{for every }s>0.
		\]
		By Lemma \ref{matrix} the right-hand side tends to infinity as $s\to\infty$, which establishes (\ref{unb}). This completes the proof.
	\end{proof}
	We can now prove the main result.
	\begin{theorem}\label{main}
		Let $A$ be a semisimple Banach algebra. Then the following are equivalent:
		\begin{enumerate}
			\item[\textnormal{(i)}] $A$ is commutative.
			\item[\textnormal{(ii)}] $\sigma\left(e^xe^y\right)=\sigma\left(e^{x+y}\right)$ for all $x,y\in A$.
			\item[\textnormal{(iii)}] There exists $K\geq0$ such that $\rho\left(e^xe^y\right)\leq K\rho\left(e^{x+y}\right)$ for all $x,y\in A$.
			\item[\textnormal{(iv)}] $\sup_{t>0}\rho\left(e^{a+tb}e^{-tb}\right)<\infty$ for all $a,b\in A$.
		\end{enumerate}
	\end{theorem}
	\begin{proof}
		If $A$ is commutative then $e^xe^y=e^{x+y}$ for all $x,y\in A$, so (i) $\Rightarrow$ (ii), and (ii) $\Rightarrow$ (iii) with $K=1$. If (iii) holds and $a,b\in A$, then taking $x=a+tb$ and $y=-tb$ gives
		\[
		\rho\left(e^{a+tb}e^{-tb}\right)\leq K\rho\left(e^{a}\right)\qquad\text{for all }t>0,
		\]
		which is (iv). Finally, (iv) $\Rightarrow$ (i) is Lemma \ref{unbounded}.
	\end{proof}
	Since an inclusion of non-empty compact sets gives the corresponding inequality of spectral radii, Theorem \ref{main} with $K=1$ also yields the following.
	\begin{corollary}\label{mainspec}
		Let $A$ be a semisimple Banach algebra. Then $A$ is commutative if and only if
		\[
		\sigma\left(e^xe^y\right)\subseteq\sigma\left(e^{x+y}\right)\qquad\text{for all }x,y\in A.
		\]
	\end{corollary}
	\begin{remark}\label{BSTcomp}
		We compare Theorem \ref{main} with the results of \cite{exp}.
		\begin{enumerate}
			\item[\textnormal{(i)}] Theorem \ref{main} contains \cite[Theorem~2.1 (i)]{exp}, since in a commutative algebra every element is central, and it contains \cite[Corollary~2.2]{exp} without invoking Kaplansky's theorem on nilpotent elements in $C^\star$-algebras.
			\item[\textnormal{(ii)}] By \cite[Remark~2.4]{exp}, condition (iii) of Theorem \ref{main} cannot be localized to a ball in $A$. This is consistent with the proof above: for fixed $a,b$ the pairs $(a+tb,-tb)$ have constant sum $a$, but leave every ball in $A\times A$ as $t\to\infty$.
		\end{enumerate}
	\end{remark}
	Semisimplicity cannot be dropped from Theorem \ref{main}. However, the spectral conditions there pass to the quotient by the radical.
	\begin{remark}\label{nonss}
		Let $A$ be an arbitrary Banach algebra and let $q\colon A\to A/\rad(A)$ be the quotient map. Since $q$ is a continuous unital homomorphism, $q\left(e^x\right)=e^{q(x)}$ for all $x\in A$; moreover $q$ is surjective, $A/\rad(A)$ is semisimple, and spectra are preserved under passage to the quotient by the radical, that is, $\sigma_A(z)=\sigma_{A/\rad(A)}(q(z))$ for every $z\in A$. Hence each of the conditions (ii)--(iv) of Theorem \ref{main} holds in $A$ if and only if it holds in $A/\rad(A)$, and so each of them is equivalent to commutativity of $A/\rad(A)$. To see that commutativity of $A$ itself cannot be concluded, let $A$ be the algebra of upper triangular matrices in $M_2(\field)$. Then $A$ is not commutative, but $\rad(A)=\field E_{12}$ and $A/\rad(A)\cong\field^2$ is commutative; indeed, for $x,y\in A$ both $e^xe^y$ and $e^{x+y}$ are upper triangular with diagonal entries $e^{x_{11}+y_{11}}$ and $e^{x_{22}+y_{22}}$, so that $\sigma\left(e^xe^y\right)=\sigma\left(e^{x+y}\right)$.
	\end{remark}
	The next example shows that the Duncan--Tullo algebra used in \cite[Example~2.3]{exp}, which satisfies $\#\sigma\left(e^xe^y\right)\leq\#\sigma\left(e^{x+y}\right)$ for all $x,y$, violates (\ref{BSTcond}) already with $K=1$ at an explicit pair of elements. By Theorem \ref{main} it violates (\ref{BSTcond}) for every $K\geq0$, since it is semisimple (its radical consists of quasinilpotent elements, of which it has none) and not commutative.
	\begin{example}\label{DTexample}
		Let $A$ be the unital Banach algebra of \cite[Example~2.3]{exp}: $A=\field\mathbf 1\oplus B$, where $B$ consists of all series $x=\sum_w\alpha_ww$ over the non-empty words $w$ in the two letters $u,v$, with $\norm{x}=\sum_w\abs{\alpha_w}<\infty$, multiplication being induced by juxtaposition of words, and $\norm{\alpha\mathbf 1+x}=\abs{\alpha}+\norm{x}$. Define $\varphi\colon A\to M_2(\field)$ by $\varphi(\mathbf 1)=I$, $\varphi(u)=E_{12}$, $\varphi(v)=E_{21}$, extended multiplicatively to words and then linearly. Each word is mapped to a product of the matrices $E_{12}$ and $E_{21}$, which has operator norm at most $1$; hence $\varphi$ extends to a bounded unital homomorphism on $A$, and in particular $\sigma_{M_2(\field)}(\varphi(z))\subseteq\sigma_A(z)$ for all $z\in A$. Now let
		\[
		x=u+9v\qquad\text{and}\qquad y=-9v.
		\]
		Then $\varphi\left(e^xe^y\right)=e^{E_{12}+9E_{21}}e^{-9E_{21}}=M(3)$, and by Lemma \ref{matrix},
		\[
		\rho_A\left(e^xe^y\right)\geq\rho\left(M(3)\right)\geq\tfrac12\abs{\tr M(3)}=\tfrac14e^{3}-\tfrac54e^{-3}>4.
		\]
		On the other hand, $x+y=u$ and $\norm{u^n}=1$ for all $n\in\mathbb N$, so that $\rho(u)=1$, and the Spectral Mapping Theorem gives
		\[
		\rho_A\left(e^{x+y}\right)=\rho_A\left(e^{u}\right)=\max_{\lambda\in\sigma(u)}\abs{e^\lambda}\leq e^{\rho(u)}=e<4.
		\]
		Hence $\rho\left(e^xe^y\right)>\rho\left(e^{x+y}\right)$, and in particular $\sigma\left(e^xe^y\right)\not\subseteq\sigma\left(e^{x+y}\right)$.
	\end{example}
	\begin{remark}
		The proof of Lemma \ref{unbounded} uses the freedom to choose both $a$ and $b$, so that the invariant subspace $V$ can be prescribed. For a fixed $a\in A$ this is no longer possible, since $V$ must then be invariant under $\pi(a)$. It would be interesting to know whether, in a semisimple Banach algebra $A$, the condition
		\[
		\sup_{b\in A,\,t>0}\rho\left(e^{a+tb}e^{-tb}\right)<\infty
		\]
		forces $a\in Z(A)$; this would be a local version of Theorem \ref{main}, in the spirit of the centrality characterizations of Pt\'ak \cite{ptak1978derivations}. We do not know the answer in general.
	\end{remark}

	\section*{Statements and Declarations}
	\begin{itemize}
		\item[(i)] The author states that there is no conflict of interest.
		\item[(ii)] The author declares that no funds, grants, or other support were received during the preparation of this manuscript.
		
	\end{itemize}
	
	\section*{Data availability}
	The manuscript contains no associated data. 	 
	
\end{document}